\documentclass[12pt]{amsart}

\usepackage[shortlabels]{enumitem}

\usepackage{preamble}
\usepackage{verbatim}
\usepackage[margin = 1in]{geometry}

\theoremstyle{definition}
\newtheorem{theorem}{Theorem}[section]
\newtheorem{thm}[theorem]{Theorem}
\newtheorem*{theorem*}{Theorem}
\newtheorem*{lemma*}{Lemma}
\newtheorem{lemma}[theorem]{Lemma}
\newtheorem{corollary}[theorem]{Corollary}
\newtheorem{prop}[theorem]{Proposition}

\newtheorem{remark}[theorem]{Remark}
\newtheorem{defn}[theorem]{Definition}

\DeclareMathOperator{\Bad}{\bf{Bad}}

\title{On metric properties of Heisenberg continued fractions in $\mathbb{R}^3$}

\author{Alexander Burch, Kyle Hambrook}

\begin{document}

\begin{abstract}
    We show that the set of points in the Heisenberg group with continued fraction coefficients $\gamma_i$ satisfying $\lim_{n \to \infty} \|\gamma_n\| = \infty$ has Hausdorff dimension equal to half that of the ambient space. This generalizes to the Heisenberg setting theorems of Good and Robert. In the process, we further refine the theory of continued fractions on the Heisenberg group, characterizing the behavior of the Gauss map when restricted to cylinder sets.
\end{abstract}

\thanks{This material is based upon work supported by the National Science Foundation under
Award No. 2400329.} 

\maketitle

\section{Introduction}
\label{intro}
The Heisenberg group $\HH$ consists of triples $(x, y, t) \in \RR^3$ under the following group law:
$$(x, y, t) * (x', y', t') = (x + x', y + y', t + t' + 2(xy' - x'y)).$$
By identifying the first two coordinates with the complex plane, we may also view the Heisenberg group as ordered pairs $(z, t) \in \CC \times \RR$ under the group law
$$(z, t) * (z',t') = (z + z', t + t' + 2 \Im(\bar z z')).$$
Note that the inverse of an element $(x,y,t)$ is given by
$$(x, y, t)^{-1} = (-x, -y, -t).$$
The Heisenberg group is also a metric space with respect to the Kor\'anyi gauge metric:
$$\|(x, y, t)\| = \sqrt[4]{(x^2 + y^2)^2 + t^2} \qquad d(h,k) = \|\inv h * k\|.$$
It follows from the definition of $d$ that \textit{left} translations by elements of $\HH$ are isometries. Under this metric, $\dim_H \HH = 4$, where $\dim_H$ denotes the Hausdorff dimension \cite{Bal03}.   

A key transformation of $\HH$ is the Kor\'anyi inversion, $\iota : \HH \setminus\{0\} \to \HH \setminus \{0\}$ given by 
$$\iota(z,t) = \rbr{\frac{-z}{|z|^2 + it}, \frac{-t}{|z|^4 + t^2}}.$$
Note that $\norm{\iota(h)} = \inv{\norm{h}}$ for all $h \in \HH \setminus \{0\}$. The Kor\'anyi inversion also behaves well with respect to the gauge metric: 
\begin{equation}\label{korinv}
    d(\iota g, \iota h) = \frac{d(g,h)}{\norm g \norm h}.
\end{equation}

The operations $*$ and $\iota$ are sufficient for defining a continued fraction algorithm $CF$, which associates a sequence of integer lattice points $\{\gamma_n\}$ to each point $g \in \HH$, consistent with the expected properties of continued fractions. 

We recall that every real number $x$ may be written  as a continued fraction in the form
$$x = a_0 + \frac{1}{a_1 + \dfrac{1}{a_2 + \dfrac{1}{\ddots}}},$$
where $a_0 \in \ZZ$, and the remaining $a_i$ are positive integers. The $a_i$ are referred to as continued fraction coefficients, continued fraction digits, or partial quotients. These expansions play an important role in the theory of Diophantine approximation. For example, a real number $x$ is said to be badly approximable if there exists a constant $c(x) > 0$, depending only on $x$, such that for all $p \in \ZZ$ and non-zero $q \in \ZZ$, 
$$\abs{x - \frac{p}{q}} > \frac{c(x)}{\abs q^2}.$$
A classical result says that a real number is badly approximable if and only if the continued fraction coefficients are bounded. 

In analogy with the simple continued fraction expansion for real numbers, there is a Hurwitz continued fraction expansion for complex numbers: for any $z \in \CC$, we have 
$$z = a_0 + \frac{1}{a_1 + \dfrac{1}{a_2 + \dfrac{1}{\ddots}}},$$
where $a_0 \in \ZZ[i]$, and $a_i \in \ZZ[i] \setminus \{0, \pm 1, \pm i\}$. Badly approximable complex numbers are defined by the same inequality. Again, we have that that a complex number is badly approximable if and only if its continued fraction coefficients are bounded.

Following Lukyanenko and Vandehey \cite{LukVan}, we now define continued fractions on the Heisenberg group. Let $\HH(\ZZ)$ denote the points of $\HH$ with integer coordinates, and let $\HH(\QQ)$ denote the points of $\HH$ with rational coordinates. Let $K \subset \HH$ denote the unit cube centered at the origin with ``lower'' faces included, i.e., 
$$K = \cbr{(x,y,t) \in \HH \mid  -1/2 \le x,y,t < 1/2}.$$
Note that $\mathrm{rad}(K) := \sup\{ \|h\| : h \in K \} = 1/\sqrt[4]{2}$. 
For each $h \in \HH$, there is a unique $\gamma \in \HH(\ZZ)$ such that $h \in \gamma \ast K$, and we think of $\gamma$ as the rounding of $h$ to the nearest lattice point. 
Let $[\cdot] : \HH \to \HH(\ZZ)$ denote this rounding map. 

\begin{defn}
    \label{HeisenbergCF}
    The continued fraction digits $CF(h) = \{\gamma_i\}$ and forward iterates $\{h_i\}$ of a point $h \in \HH$ are defined inductively by 
    \begin{align*}
        \gamma_0 &= [h] & h_0 &= \inv \gamma_0 * h, \\
        \gamma_{i+1} &= [\iota(h_i)] & h_{i+1} &= \inv \gamma_{i+1} * \iota(h_i).
    \end{align*}
    The algorithm terminates if for some $i$ we have $h_i = 0$, since $\iota(0)$ is undefined. Note that $h_i \in K$ for all $i \ge 1$. We also define the map $T : K \to K$ by 
    $$T(h) = \inv{[\iota (h)]}\iota(h),$$
    in analogy with the Gauss map of real continued fraction theory. Note $T^i(h) = h_i$ for $i 
    \geq 1.$ We refer to $K$ as the {fundamental domain} of the continued fraction algorithm. (Other choices of fundamental domain are possible, but they may produce algorithms with  different properties.  See \cite{LukVan}.) 
\end{defn}
Given a finite sequence $\{\gamma_i\}_{i=0}^n$, we form a continued fraction via
$$[\gamma_0 ; \gamma_1, \dots, \gamma_n] = \gamma_0 *\iota(\gamma_1 * \iota (\gamma_2 * \dots \iota(\gamma_n))),$$
provided that this is well-defined.

As in the case of simple and Hurwitz continued fractions, there is a sense in which a Heisenberg element ``equals" its continued fraction expansion, even when that expansion is infinite. We summarize the main results along these lines.

\begin{prop}[Theorem 3.10 and Theorem 3.21 in \cite{LukVan}]\label{finite rational infinite irrational}
    Let $h \in \HH$ and $CF(h) = \cbr{\gamma_i}$.  
    \begin{enumerate}
        \item If $h$ is a Heisenberg rational, then its continued fraction sequence is finite, say $CF(h) = \cbr{\gamma_i}_{i=0}^{n}$. In this case,  
        $$
[\gamma_0 ; \gamma_1, \dots, \gamma_n] = h.
        $$
        \item If $h \in \HH \setminus \HH(\QQ)$, then its continued fraction sequence is infinite, say $CF(h) = \cbr{\gamma_i}_{i=0}^{\infty}$. In this case, 
        $$\lim_{n \to \infty}[\gamma_0 ; \gamma_1, \dots, \gamma_n] = h.$$
    \end{enumerate}
\end{prop}

Given the recursive structure of continued fraction expansions, it is natural to ask for the Hausdorff dimension of sets of real numbers defined in terms of continued fraction expansions. It is well known that the set of badly approximable real numbers, i.e., the set of real numbers with bounded continued fraction coefficients, has Hausdorff dimension equal to 1. It is natural then to ask for the Hausdorff dimension of the set of real numbers with diverging continued fraction digits. Good proved the following theorem answering this question. 

\begin{theorem}[Good's Theorem, \cite{Goo41}]
    $$\dim_H\rbr{\{x \in \RR \mid \lim_{n \to \infty} a_i = \infty\}}= \frac{1}{2}.$$
\end{theorem}

These results have been generalized to Hurwitz continued fractions in $\CC$ by Robert. Specifically, Robert showed that the badly approximable complex numbers have Hausdorff dimension equal to 2 (see \cite{GonThesis}) and proved the following theorem. 

\begin{thm}[Good's Theorem for Hurwitz Continued Fractions, \cite{Gon20}]\label{good theorem Hurwitz}
 $$\dim_H\rbr{\{z \in \CC \mid \lim_{n \to \infty} |a_i| = \infty\}} = 1.$$
\end{thm}

We consider this phenomenon on the Heisenberg group. As in the real and complex cases, there is an analogous notion of ``badly approximable points in $\HH$," to be defined in Section \ref{confrac}. 
Lukyanenko and Vandehey \cite{LV20} proved the badly approximable points of $\HH$ satisfy the following expected theorems. (Since it is short and a nice application of the theory, we also give a proof of Theorem \ref{badiffbounded} in Section \ref{confrac}.)

\begin{theorem}[Theorem 3.4, \cite{LV20}]
    \label{badiffbounded}
    A point $h \in \HH$ is badly approximable if and only if the continued fraction digits of $h$ are bounded in norm.
\end{theorem}

\begin{theorem}[Theorem 1.9, \cite{LV20}]
    \label{badfullhaus}
    Let $\Bad\HH$ denote the set of badly approximable points in $\HH$. Then $\dim_H \Bad \HH = 4$.
\end{theorem}

Thus we see that the badly approximable points of $\RR$, $\CC$, and $\HH$ are sets of full Hausdorff dimension. And, in the cases of $\RR$ and $\CC$, the sets of continued fractions with digits going to infinity are ``half-dimensional''. Our main result  says that the same is true for the Heisenberg group. 

\begin{thm}[Good's Theorem for Heisenberg Continued Fractions]
\label{goodsthmHeisenberg}
    $$\dim_H\rbr{\{g \in K \mid CF(g) = \cbr{\gamma_i}_{i=1}^\infty, \lim_{n \to \infty} \norm{\gamma_i} = \infty\}} = 2$$
\end{thm}

\subsection{Structure of the Paper} In Section \ref{siegel}, we introduce Siegel coordinates, which are essential in establishing the needed properties of the continued fraction algorithm. 
In Section \ref{confrac}, we collect the necessary foundational results on Heisenberg continued fractions, including the recurrence relation for the continuants. In Section \ref{recursiveprop}, we develop some additional properties of Heisenberg continued fractions related to the recurrence relation. 
Section \ref{cylinder sets section} defines cylinder sets and establishes their relevant properties. 
In Section \ref{goodsthmprf}, we use the Generalized Jarn\'ik Lemmas of \cite{GonThesis}, \cite{Gon20} together with the results on continued fractions from earlier sections to prove Theorem \ref{goodsthmHeisenberg}. 

\subsection{Notes on the Proof of Theorem \ref{goodsthmHeisenberg}} 
We essentially follow the path laid out by Robert \cite{Gon20} in his proof of Good's theorem for Hurwitz continued fractions (i.e., Theorem \ref{good theorem Hurwitz} above). 
The more complicated structure of the Heisenberg group makes everything a bit harder, but the main source of the difficulties is the complicated recursive relation governing the continuants $q_n$ of Heisenberg continued fractions (see Defintion \ref{recurrence definition}). 
Indeed, Robert's proof frequently exploits the simpler recursive relation 
governing the continuants of a Hurwitz continued fraction sequence in ways we are unable to.
Fortunately, Corollary \ref{denombounds} (essentially equivalent to a Corollary 6 of Vandehey \cite{Vandehey_2016}) gives an approximate relationship between $|q_n|$ and $|q_{n-1}|$ that often turns out to be sufficient (though sometimes with a bit more work).  

The difference between our proof and Robert's proof is illustrated especially well by comparing our Lemma \ref{bilipschitz} to Robert's Lemma 2.3 in \cite{Gon20}. 
Both lemmas shows that the Gauss map (for their respective settings) is bi-Lipschitz when restricted to so-called cylinder sets. 
However, our lemma explicitly computes the bi-Lipschitz constants; Robert's lemma does not. We need these constants (and our Corollary \ref{denombounds}) to check certain inequalities in the hypotheses of the Generalized Jarn\'ik Lemmas. Robert does not need these constants because he is able to obtain the necessary bounds via the $q_n$ recurrence relation directly. 
Our method of proving Lemma \ref{bilipschitz} is also different. Lemma 2.3 of \cite{Gon20} is essentially an immediate consequence of elementary properties of linear fractional transformations. By contrast, the proof of our Lemma \ref{bilipschitz} relies in an essential way on how well elements of $\HH$ are approximated by their truncated continued fraction expansions.

\subsection{AI Disclosure} AI was not used at any point in the writing of this paper nor the development of these results.

\section{Geometric and Siegel Coordinates}
\label{siegel}
We introduced the Heisenberg group as a group whose underlying set consists of the tuples $(x,y,t) = (z,t) \in \RR^3 = \CC \times \RR$. But it is extremely useful to also consider the Heisenberg group in a second coordinate system. 

Note that the map 
$$(z,t) \mapsto (z(1+i),|z|^2+it)$$
is a bijection from $\RR^3$ onto the set $\calS \subset \CC^2$ of pairs $(u,v)$ such that
$$\Re(2v) - \abs{u}^2 = 0.$$ 
The inverse map takes $(u,v)$ to the pair $(z,t)$ where $z = u/(1+i)$ and $|z|^2+it = v$. Each point $h = (z, t)$ in $\mathbb{H}$ is identified  with its image $(u,v) = (z(1+i),|z|^2+it)$ in $\calS$; 
we call $(z,t)$ the \textbf{geometric coordinates} of $h$ and $(u,v)$ the \textbf{Siegel coordinates} of $h$. 

We now explore some of the advantages of working in $\calS$. Note that if $h = (u,v) \in \calS$, then 
$$\|h\| = |v|^{1/2}$$
which is convenient in many computations. In this model, the group law now takes the form
$$(u_1, v_1) * (u_2, v_2) = (u_1 + u_2, v_1 + v_2 + \bar{u_1}u_2).$$
Using this, we obtain the following formula for the distance between two points: 
$$d((u_1, v_1), (u_2, v_2)) = \abs{\bar v_1 - \bar u_1 u_2 + v_2}^{1/2}.$$
The Kor\'anyi inversion takes the following form in Siegel coordinates:
\begin{equation}\label{korsiegel}
    \iota(u, v) = \rbr{-\frac{u}{v}, \frac{1}{v}}.
\end{equation}

The following observation is also useful. Define $\PP_\CC^2$ to be projective $2$-space over $\CC$. Let $\JJ$ denote the matrix, 
$$\JJ = \begin{pmatrix}
    0 & 0 & 1 \\
    0 & -1 & 0 \\
    1 & 0 & 0
\end{pmatrix}.$$
For $x = (x_0: x_1: x_2), y = (y_0: y_1: y_2) \in \PP_\CC^2$, define $\JJ(x, y)$ to be
$$\JJ(x, y) = \bar{\begin{pmatrix}
    x_0 & x_1 & x_2
\end{pmatrix}} \begin{pmatrix}
    0 & 0 & 1 \\
    0 & -1 & 0 \\
    1 & 0 & 0
\end{pmatrix}\begin{pmatrix}
    y_0 \\ y_1 \\ y_2
\end{pmatrix}$$
where $x, y \in \PP_\CC^2$. Now identify a point $(u,v) \in \calS$ with the point $(1 : u : v) \in \PP_\CC^2$. We see then that
$$\JJ\rbr{\rbr{1: u_1: v_2}, \rbr{1: u_2: v_2}} = \bar{\begin{pmatrix}
    1 & u_1 & v_1
\end{pmatrix}} \begin{pmatrix}
    0 & 0 & 1 \\
    0 & -1 & 0 \\
    1 & 0 & 0
\end{pmatrix}\begin{pmatrix}
    1 \\ u_2 \\ v_2
\end{pmatrix} = \bar v_1 - \bar u_1 u_2 + v_2,$$
which is precisely the term in $d((u_1, v_1), (u_2, v_2))$. More generally, assuming $D_1, D_2 \ne 0$, we have 
\begin{equation}\label{distance}
    d\rbr{\rbr{\frac{u_1}{D_1}, \frac{v_1}{D_1}}, \rbr{\frac{u_2}{D_2}, \frac{v_2}{D_2}}} = \abs{\frac{D_2\bar v_1 - \bar u_1 u_2 + \bar D_1v_2}{\bar D_1 D_2}}^{1/2}.
\end{equation}
We see then that $\JJ\rbr{\rbr{D_1, u_1, v_2}, \rbr{D_2, u_2, v_2}}$ is the numerator of the the distance between $(u_1/D_1, v_1/D_1)$ and $(u_2/D_2, v_2/D_2)$.

We conclude this section by showing that points in $\HH$ have integer geometric coordinates if and only if they have integer Siegel coordinates. Define $\calS(\QQ)$ and $\calS(\ZZ)$ to be points with rational Siegel coordinates and points with integral Siegel coordinates, respectively.  It's clear from the definition of $\calS$ that $\HH(\QQ) = \calS(\QQ)$. To see that $\HH(\ZZ) = \calS(\ZZ)$, observe that if $(a + bi, c+di) \in \calS(\ZZ)$, then by definition, we must have $(a^2 + b^2)/2 = c$, so $a+bi$ is divisible by $1 + i$. Thus $(a+bi, c+di)$ is integral when written in geometric coordinates. The converse is immediate. 

\section{Fundamental Properties of Heisenberg Continued Fractions}
\label{confrac}

Many classical properties of continued fractions hold for the algorithm $CF$ defined in Definition \ref{HeisenbergCF}, and we summarize the results relevant to this paper. We will work primarily in Siegel coordinates throughout this section. 

We recall that in the classical continued fraction theory, given an irrational number $x \in \RR$ with continued fraction expansion $[a_0 ; a_1, a_2, \dots]$, good rational approximations of $x$ are given by $[a_0 ; a_1, \dots, a_n] = p_n/q_n$, where $\gcd(p_n, q_n) = 1$. Moreover, there is a simple recursive formula computing $p_n$ and $q_n$. The same holds for continued fractions on the Heisenberg group. 

\begin{defn}[Recurrence Relation]\label{recurrence definition}
    Let $\{\gamma_i\}_{i=1}^\infty$ be a sequence of elements of $\HH(\ZZ)$ represented in the Siegel model by $\{(\alpha_i, \beta_i)\}_{i=1}^\infty$. Let $(q_{-2}, r_{-2}, p_{-2}) = (1, 0, 0)$ and $(q_{-1}, r_{-1}, p_{-1}) = (0,0,-1)$. Define, recursively, for $n \ge 0$, 
    $$\begin{pmatrix}
        q_{n+1} \\ r_{n+1} \\ p_{n+1}
    \end{pmatrix} = \begin{pmatrix}
        q_n & (-1)^n (\bar{r_nq_{n-1} - q_nr_{n-1}}) & -q_{n-1} \\
        r_n & (-1)^n(\bar{p_nq_{n-1} - q_np_{n-1}}) & -r_{n-1} \\
        p_n & (-1)^n (\bar{p_nr_{n-1} - r_np_{n-1}}) & -p_{n-1}
    \end{pmatrix} \begin{pmatrix}
        -\beta_{n+1} \\ \alpha_{n+1} \\1
    \end{pmatrix}.$$
    We denote the matrix above by $Q_n$ and the quantities in the middle column by $\tilde q_n, \tilde r_n, \tilde p_n$, respectively. 
\end{defn}

\begin{theorem}
    [Theorem 3.18, \cite{LukVan}]
    \label{recurrencerelation}
    With notation as above, we have 
    $$[0 ; \gamma_1, \dots, \gamma_n] = \rbr{\frac{r_n}{q_n}, \frac{p_n}{q_n}}.$$
\end{theorem}

Every infinite sequence of positive integers occurs as the simple continued fraction expansion of a real number. For Hurwitz continued fractions in $\CC$, the situation is slightly more complicated. However, for any infinite sequence in $\ZZ[i]$ that is bounded below by $\sqrt{8}$, the corresponding continued fraction converges to a complex number. For Heisenberg continued fractions, we have the following. 

\begin{prop}
    [Convergence Property, Theorem 3.7, \cite{LukVan}] 
    \label{pringsheim}
    Suppose that $\cbr{\gamma_i}$ is a sequence $\HH(\ZZ)$ such that $\norm{\gamma_i} \ge 2 + \sqrt[4]{1/2}$ for all $i$. Then $[\gamma_0 ; \gamma_1, \gamma_2, \dots] = g$ converges and $CF(g) = \cbr{\gamma_i}$.
\end{prop}

For simple continued fraction expansions of real numbers and Hurwitz continued fractions of complex numbers, the absolute values of the continuants $|q_n|$ form a strictly increasing sequence tending to infinity. In the case of Heisenberg continued fractions, the $|q_n|$ do tend to infinity, but we do not know if they form a strictly increasing sequence. 
We do, however, have the following result, which is immediate upon combining Theorems 3.11, 3.14, 3.21 and Remark 3.12 of \cite{LukVan}. 

\begin{prop}
    [Growth Property, \cite{LukVan}] 
    \label{denomincreasing}
    Let $h \in K$. 
    Then $\abs{q_n} \ge 2^{n/2}$. Moreover, if $\|\gamma_i\| \ge 2$ for all $i$, then the $|q_n|$ are strictly increasing. 
\end{prop}

Many important results on simple  and Hurwitz continued fractions are proven using the recurrence relation defining the convergent pairs $(p_n, q_n)$ associated to a continued fraction sequence. However, the analogous recurrence relation for $(p_n, q_n, r_n)$ in the Heisenberg setting (given by Theorem \ref{recurrencerelation}) is difficult to work with, and it does not give good control over the growth of the sequence $q_n$. Fortunately, the following lemma offers a way to control this growth that is sufficient for our purposes.

\begin{lemma}
    [Corollary 6, \cite{Vandehey_2016}]
    \label{denomgrowth}
    Let $h \in K$ with forward iterates $h_i = T^i(h) = (u_i,v_i) \in \mathcal{S}$. Then
    $$|q_{n-1}| \asymp |v_{n-1} q_n|,$$
    with implicit constant $\mathcal R^2$, 
    where 
    $$\calR \coloneq \prod_{n=1}^\infty (1 + 2^{-n/4})^2.$$
\end{lemma}
Note that above and throughout the paper, we write ``$A \asymp B$ with implicit constant $C$" to mean that $B/C \le A \le BC$.

Rather than work with Lemma \ref{denomgrowth} directly, we often make use of it through the following observation. 

\begin{corollary}
    \label{denombounds}
    Let $h \in K$ with continued fraction digits $\gamma_i = (\alpha_i,\beta_i) \in \mathcal{S}$. 
    Then $\abs{q_{n+1}} \asymp  \abs{\beta_{n+1}q_n}$ with implicit constant $16\calR^2$.
\end{corollary}

\begin{proof}
Since $\gamma_{n+1} = [\iota h_n]$ and $h_n = (u_n,v_n) \in K$, we have 
$$
||\beta_{n+1}|^{1/2} - |v_n|^{-1/2}| 
= | \|\gamma_{n+1}\| - \|i h_n\||
\leq d(\gamma_{n+1},\iota h_n) \leq \dfrac{1}{\sqrt[4]{2}} \leq \dfrac{|v_n|^{-1/2}}{\sqrt{2}}
$$
It follows that $|\beta_{n+1}| \asymp |1/v_{n}|$ with implicit constant (less than) 16.
Applying Lemma \ref{denomgrowth} gives the desired result. 
\end{proof}

As in the theory of simple and Hurwitz continued fractions, the Heisenberg rationals $(r_n/q_n, p_n/q_n)$ associated to the continued fraction of $h$ offer good approximations of $h$. The following lemma shows in what sense this holds. 
\begin{lemma}
    [Approximation Bound, Theorem 1, \cite{Vandehey_2016}] \label{convergentdistance_v}
    Let $h \in \calS$ be a point having at least the continued fraction digits  $\gamma_0, \gamma_1,\ldots,\gamma_n$. Then 
    $$d\rbr{\rbr{\frac{r_n}{q_n}, \frac{p_n}{q_n}}, h} \asymp \abs{\frac{v_{n}}{q_n^2}}^{1/2},$$
    with implicit constant $\calR$. In particular, we have 
    $$d\rbr{\rbr{\frac{r_n}{q_n}, \frac{p_n}{q_n}}, h} \le \frac{\sqrt[4]2 \calR}{|q_n|}.$$
\end{lemma}
Note: The proof of Theorem 1 in \cite{Vandehey_2016} is correct, but the statement incorrectly has $v_{n+1}$ instead of $v_n$. 

Finally, we will need the following approximation property, essentially saying that the convergents give the best possible approximations of a Heisenberg element $h$, up to a constant multiplier. 

\begin{thm}
    [Best Approximation Property, Theorem 4, \cite{Vandehey_2016}] 
    \label{approximation}
    Let $h \in \HH$ be an irrational point with $n$-th convergent $(r_n/q_n,p_n/q_n)$. Let $(R/Q, P/Q)$ be a different rational point written in Siegel coordinates and in lowest terms. If 
    $$|Q| < \frac{1}{\sqrt 2 \calR^2}|q_n|,$$
    then 
    $$d\rbr{\rbr{\frac{R}{Q}, \frac{P}{Q}}, h} > d\rbr{\rbr{\frac{r_n}{q_n}, \frac{p_n}{q_n}}, h} \ge \frac{\abs{v_{n}}^{1/2}}{\calR\abs{q_n}}.$$
\end{thm}

The Best Approximation Property is the key tool needed to motivate and characterize the badly approximable points of $\HH$.

\begin{defn}
    A point $h \in \HH$ is said to be \textbf{badly approximable} if for all $(R/Q, P/Q) \in \calS(\QQ)$, there exists a constant $c(h) > 0$ depending only on $h$ such that 
    $$d \rbr{\rbr{\frac{R}{Q}, \frac{P}{Q}}, h} \ge \frac{c(h)}{\abs{Q}}.$$
\end{defn}

Note that in the real case and complex cases, the corresponding term $c(x)/\abs{q}^2$ has an exponent of $2$, whereas in the Heisenberg case, the  ``right" choice of exponent (known as the Diophantine exponent)  is actually $1$, as argued in \cite{LV20}. 

We now offer a proof of Theorem \ref{badiffbounded}, which states that a point in the Heisenberg group is badly approximable if and only if its continued fraction digits are bounded in norm. Note that in the following proof, ``$A\gg B$'' means that there is some constant $C>0$ such that $A \ge CB$. 

\begin{proof}
    [Proof of Theorem \ref{badiffbounded}] First, suppose that $h$ is badly approximable. Then by Theorem \ref{approximation}, the $\abs{v_n}$ must be bounded below by some constant, and hence the $\abs{\beta_n}$ must be bounded above by Corollary \ref{denombounds}.

    For the reverse direction, suppose that the continued fraction digits of $h$ are bounded above by $M > 0$. 
    Since $|q_n|$ is unbounded (Lemma \ref{denomgrowth}), well-ordering of $\NN$ furnishes an $n$ such that 
    $$\frac{\abs{q_{n-1}}}{\sqrt 2 \calR^2 } < \abs Q \le \frac{\abs{q_n}}{\sqrt 2 \calR^2}.$$
    By Theorem \ref{approximation}, this implies that 
    \begin{align*}
        d \rbr{\rbr{\frac{R}{Q}, \frac{P}{Q}}, h} \ge \frac{\abs{v_{n}}^{1/2}}{\calR \abs{q_n}} \gg \frac{1}{M \abs{q_n}} \gg \frac{1}{M \abs{\beta_n q_{n-1}}} \gg \frac{1}{M^2 \abs{q_{n-1}}} \gg \frac{1}{M^2 \abs{Q}},
    \end{align*}
    where the implicit constant does not depend on $Q$ nor $M$. Note that we have used Corollary \ref{denombounds} to obtain the third inequality. Then $h$ is badly approximable, as claimed. 
\end{proof}

\section{Further Properties of the Recurrence Relation}
\label{recursiveprop}
In this section, we derive some technical properties of the recurrence relation for $r_n, p_n, q_n$ given in Definition \ref{recurrence definition}. Recall that $Q_n$ is the matrix appearing in Definition \ref{recurrence definition} and that $\tilde q_n, \tilde r_n, \tilde p_n$ are the quantities in the middle column of $Q_n$.  The matrix $\mathbb{J}$ is defined in Section \ref{siegel}. 

The following lemma offers an essential identity concerning the tuples $(q_n, r_n, p_n)$ and $(\tilde q_n, \tilde r_n, \tilde p_n)$ from Definition \ref{recurrence definition}. 

\begin{lemma}[Lemma 3.17 \cite{LukVan}]
\label{matrixrelations}
For any sequence $\{\gamma_i\}_{i=1}^{\infty}$ of elements of $\mathbb{H}(\ZZ)$, 
we have $\inv Q_n = \JJ Q_n^\dagger \JJ$. Expanding this gives
\begin{multline*}
    \bar{\begin{pmatrix}
        -p_n & r_n & -q_n \\
        -\tilde p_n & \tilde r_n & -\tilde q_n \\
        p_{n-1} & -r_{n-1} & q_{n-1}
    \end{pmatrix}} \\
    = (-1)^n \begin{pmatrix}
        p_n \tilde r_n - \tilde p_n r_n & \tilde p_n q_n - \tilde q_n p_n & r_n \tilde q_n - \tilde r_n q_n \\
        p_{n-1}r_n - p_nr_{n-1} & p_nq_{n-1} - p_{n-1}q_n & r_{n-1}q_n - r_nq_{n-1} \\
        p_{n-1}\tilde r_n - \tilde p_n r_{n-1} & \tilde p_nq_{n-1} - p_{n-1}\tilde q_n & r_{n-1}\tilde q_n - \tilde r_n q_{n-1}
    \end{pmatrix}
\end{multline*}
\end{lemma}

There is another way of interpreting the recurrence relation for $(p_n,q_n,r_n)$. Recall from Section \ref{siegel} that we may view $\calS$ as a subset of $\PP_\CC^2$, projective $2$-space over $\CC$, via the map 
$$(u, v) \mapsto (1: u: v).$$
In this setting, the matrices $Q_n$ naturally act on points $(1 : u : v) \in \PP_2^\CC$ via matrix multiplication. This leads to the following 
\begin{defn}
    For $\gamma = (\alpha,\beta) \in \calS$, define $A_\gamma$ to be the matrix 
    $$A_\gamma \coloneq \begin{pmatrix}
        -\beta & -\bar \alpha & -1 \\
        \alpha & 1 & 0 \\
        -1 & 0 & 0
    \end{pmatrix}.$$
\end{defn}
It can be shown that for a point $h = (1: u: v) \in \PP_\CC^2$ such that $h \ne \inv \gamma$, that 
    $$A_\gamma \begin{pmatrix}
        1 \\ u \\ v
    \end{pmatrix} = \iota(\gamma * h).$$
    That is, $A_\gamma$ acts by translating by $\gamma$ on the right and then inverting the result. 
    This leads to the following recurrence, which is an equivalent form of Definition \ref{recurrence definition}. 

\begin{thm}
    For any sequence $\{\gamma_i\}_{i=1}^{\infty}$ of elements of $\mathbb{H}(\ZZ)$, 
    $$Q_n = Q_{n-1} A_{\gamma_{n}} = A_{\gamma_1} A_{\gamma_2} \dots A_{\gamma_{n}}.$$
\end{thm}

For simple continued fractions, 
the following useful identity is obtained by induction from the recurrence relation $q_n = a_n q_{n-1} + q_{n-1}$: 
For any sequence of positive integers $\cbr{a_i}_{i=1}^{\infty}$ and any non-zero $x \in \RR$, \begin{equation*}
    [0;a_1,a_2,\ldots,a_{n},x] = \frac{x p_{n} + p_{n - 1}}{x q_{n} + q_{n - 1}}.
    \end{equation*}
An analogous identity holds for Hurwitz continued fractions and the proof is identical.   

The next proposition is the Heisenberg analog of the identity above. It is central to our proof of Theorem \ref{goodsthmHeisenberg}. 
To our knowledge, it is new.

\begin{prop}
    \label{linfracmap}
    Let $h = (u,v)$ be a non-zero Heisenberg element in Siegel coordinates.
    Let $\{\gamma_i\}_{i=1}^n$ be a sequence where $\gamma_i = (\alpha_i, \beta_i) \in \mathcal{S}(\ZZ)$, and write $(r_n/q_n, p_n/q_n)$ for the associated sequence of convergents. 
    Then 
    $$[0; \gamma_1, \dots, \gamma_n, h] = \rbr{\frac{-vr_n + u\tilde r_{n} + r_{n-1}}{-vq_n + u\tilde q_{n} + q_{n-1}}, \frac{-vp_n + u\tilde p_{n} + p_{n-1}}{-vq_n + u\tilde q_{n} + q_{n-1}}}.$$
\end{prop}

\begin{remark}
    Under the map $\calS \into \PP_\CC^2$, we see that
    $$\rbr{\frac{-vr_n + u\tilde r_{n} + r_{n-1}}{-vq_n + u\tilde q_{n} + q_{n-1}}, \frac{-vp_n + u\tilde p_{n} + p_{n-1}}{-vq_n + u\tilde q_{n} + q_{n-1}}} = Q_n \begin{pmatrix}
        1 \\ -u/v \\ 1/v
    \end{pmatrix} = Q_n \iota(h).$$
\end{remark}

\begin{proof}[Proof of Proposition \ref{linfracmap}]
    Proceed by induction on $n$. There are two base cases to check, $n= -1$ and $n= 0$. For the first base case, it suffices to check that 
    $$u = \frac{-vr_{-1} + u \tilde r_{-1} + r_{-2}}{-vq_{-1} + u\tilde q_{-1} + q_{-2}}, \quad v = \frac{-vp_{-1} + u\tilde p_{-1} + p_{-2}}{-vq_{-1} + u\tilde q_{-1} + q_{-2}}.$$
    We compute $\tilde q_0, \tilde r_0, \tilde p_0$ as follows. Since the initializing values are real, taking conjugates is immaterial, so from Definition 3.3, 
    \begin{align*}
        \tilde r_{-1} &= (-1)(r_{-1}q_{-2} - q_{-1}r_{-1}) \\
        \tilde p_{-1} &= (-1)(p_{-1}q_{-2} - q_{-1}r_{-2}) \\
        \tilde q_{-1} &= (-1)(p_{-1}r_{-2} - r_{-1}p_{-2}).
    \end{align*}
    The only nonzero entry is $p_{-1}q_{-2} = -1$, so we conclude that 
    $$\tilde r_{-1} = 0, \quad \tilde p_{-1} = 1, \quad \tilde q_{-1} = 0.$$
    Plugging in these values establishes the needed equality. 

    For the second base case, we check that 
    $$[0; h] = \rbr{\frac{-vr_0 + u\tilde r_{0} + r_{-1}}{-vq_0 + u\tilde q_{0} + q_{-1}}, \frac{-vp_0 + u\tilde p_{0} + p_{-1}}{-vq_0 + u\tilde q_{0} + q_{-1}}}.$$
    Noting that $(q_0, r_0,p_0) = (1,0,0)$, we have $(\tilde q_0, \tilde r_0, \tilde p_0) = (0, 1, 0)$. Plugging in these values yields 
    $$\rbr{\frac{-vr_0 + u\tilde r_{0} + r_{-1}}{-vq_0 + u\tilde q_{0} + q_{-1}}, \frac{-vp_0 + u\tilde p_{0} + p_{-1}}{-vq_0 + u\tilde q_{0} + q_{-1}}} = \rbr{-\frac{u}{v}, \frac{1}{v}},$$
    which is the expected result, since $[0; h] = (-u/v, 1/v)$.

    Next, assume the claim holds for $n$. Observe that 
    \begin{align*}
        Q_{n+1} \iota(h) 
        = Q_{n} A_{\gamma_{n+1}} \iota(h) 
        = Q_n \iota(\gamma_{n+1} * \iota(h)) 
        = [0; \gamma_1, \dots, \gamma_n, \gamma_{n+1}, h],
    \end{align*}
    where the final equality is just the inductive hypothesis. 
\end{proof}

\section{Cylinder Sets}\label{cylinder sets section}

We need to establish some important properties of cylinder sets, which we now define in the Heisenberg context. 
Let $\Gamma = \{\gamma_i\}_{i=1}^\infty$ be a sequence of points in $\mathbb{H}(\ZZ)$. For $h \in K$, define $CF^n(h)$ to be the $n$-th digit of the continued fraction expansion. Define the \textbf{$n$-th level cylinder of  $\Gamma$} to be 
$$\mathcal C_n(\Gamma) \coloneq \{h \in K \mid CF^i(h) = \gamma_i, \forall 1 \le i \le n\}.$$
We declare such a sequence $\Gamma$ to be \textbf{admissible} if $\mathcal C_n(\Gamma) \ne \emptyset$ for all $n$. Denote the set of admissible sequences by $\Omega^\HH$. 
\begin{remark}
    By Proposition \ref{pringsheim} (the Convergence Property), if $\Gamma = \cbr{\gamma_i}$ is any sequence in $\HH(\ZZ)$ satisfying $\|\gamma_i\| \ge 2 + \sqrt[4]{1/2}$, then $\Gamma \in \Omega^\HH$. For convenience, we define $\theta = 2 + \sqrt[4]{1/2}$ for the remainder of this section.
\end{remark}
\begin{lemma}
    \label{lincombsbndedbelow}
    There exists an absolute constant $k > 0$ such that for any $g, h \in K$, where 
    $$\|CF_1(g)\| \ge 3, \quad \|CF_1(h)\| \ge 3,$$
    and any $g', h' \in \HH(\ZZ)$, $g' \ne h'$, 
    $$d(g'*g, h'*h) > k.$$
\end{lemma}
\begin{proof}
    We work in geometric coordinates throughout this proof. Since left translations are isometries, it suffices to prove the lemma in the case that $g' = 0$. Next, $d(g, h' * h) \ge d(g, (1,0,0) * h)$ and $d(g, h' * h) \ge d(g, (0,0,1)* h)$, so it suffices to handle these two cases. For the first case, note that 
    $$\|\iota g\| = \|\gamma_1 * g_1\|,$$
    where $\gamma_1$ is the first digit of the continued fraction expansion and $g_1 \in K$. By reverse triangle inequality, 
    $$\|\iota g\| \ge \|\gamma_1\| - \|g_1\| \ge \theta - \|g_1\| \ge 3 - \sqrt[4]{1/2} > 2.$$
    Thus, 
    $$\|g\|, \|h\| \le \frac{1}{3 - \sqrt[4]{1/2}} < \frac{1}{2}.$$
    Next, 
    $$\|(0,0,1) * h\|, \|(1,0,0) * h\| \ge 1 - \frac{1}{3 - \sqrt[4]{1/2}}.$$
    Thus, we conclude that 
    $$d(g,  h' * h) \ge \abs{\frac{1}{3 - \sqrt[4]{1/2}} - \rbr{1 - \frac{1}{3 - \sqrt[4]{1/2}}}} = 1 - \frac{2}{3 - \sqrt[4]{1/2}} > 0.$$
\end{proof}
It is noteworthy that the proof above does not work with $3$ replaced by $\theta$, since $\theta - \sqrt[4]{1/2} = 2$, which risks a $0$ in the final line.

For a set $A \subset \HH$, let $|A|$ denote the diameter of the set, with respect to the Heisenberg metric.  

\begin{lemma}
    \label{cylinderbounds}
    Let $\theta > 0$. Let $\Omega^{\mathbb{H}}_{\theta}$ be the set of admissible sequences $\Gamma = \cbr{\gamma_i}_{i=1}^{n}$ that satisfy $\|\gamma_i\| \geq \theta$ for all $i$. Let $E_{\theta} = \cbr{h \in K : CF(h) \in \Omega^{\mathbb{H}}_{\theta}}$. 
Then there is a constant $\omega > 0$ such that
$$\forall \Gamma \in \Omega^{\mathbb{H}}_{\theta}, \quad \forall n \in \NN, \quad \frac{\omega}{|q_n(\Gamma)|} \le |\mathcal C_n(\Gamma) \cap E_\theta| \le |\mathcal C_n(\Gamma)| \le \frac{2\sqrt[4]{2} \calR}{|q_n(\Gamma)|},$$
where $q_n$ denotes the $n$-th continuant of the sequence $\Gamma$. 
\end{lemma}

\begin{proof}
    The central inequality is trivial. The rightmost inequality follows from Theorem \ref{convergentdistance_v}. Indeed, if $g, h \in \mathcal C_n(\Gamma)$, then we have 
    $$d\rbr{\rbr{\frac{r_n}{q_n}, \frac{p_n}{q_n}}, g} \le \frac{\sqrt[4]2 \calR}{|q_n|}, \quad d\rbr{\rbr{\frac{r_n}{q_n}, \frac{p_n}{q_n}}, h} \le \frac{\sqrt[4]2 \calR}{|q_n|}.$$
    Adding the two inequalities and applying the triangle inequality gives the result 
    $$d(g, h) \le \frac{2\sqrt[4]2 \calR}{|q_n|}.$$
    
    For the leftmost inequality, define the constant 
    $$\xi = [(0, 9i); (0, 9i), (0, 9i), \dots].$$
    Note that $(0, 9i)$ defines a Heisenberg number in Siegel coordinates, and the continued fraction converges because $\|(0, 9i)\| = 3 \ge \theta$, so $\xi$ is well-defined. We can calculate $\xi$ explicitly: Note that $\xi = [(0, 9i); \xi]$, therefore if $\xi = (u, v)$, then 
    \begin{align*}
        (u,v) 
        = (0, 9i) * \iota(u, v) 
        = (0, 9i) * (-u/v, 1/v) 
        = (-u/v, 9i + 1/v). 
    \end{align*}
    Looking at the first and second coordinates, this implies 
\begin{align*}
u = -u/v \quad \text{and} \quad v^2 - 9iv - 1 = 0. 
\end{align*}
    The discriminant of the quadratic is negative, and since the $v$ coefficient is imaginary, the solution to the quadratic is purely imaginary (and non-zero). Then $u = -u/v$ implies that $u = 0$. So we write $\xi = (0, v)$, where $v \ne 0$ is purely imaginary. Then the following elements lie in $\mathcal C_n(\Gamma) \cap E_\theta$:
    $$g = [0; \gamma_1, \dots, \gamma_n, \xi], \quad h = [0; \gamma_1, \dots, \gamma_n, \inv \xi].$$
    By Proposition \ref{linfracmap}, we have
    \begin{align*}
        g &= \rbr{\frac{-vr_n + r_{n-1}}{-vq_n + q_{n-1}}, \frac{-vp_n + p_{n-1}}{-vq_n + q_{n-1}}} \\
        h &= \rbr{\frac{vr_n + r_{n-1}}{vq_n + q_{n-1}}, \frac{vp_n + p_{n-1}}{vq_n + q_{n-1}}}.
    \end{align*}
    Then $d(g,h)$ is given by 
    $$d(g,h) = \abs{\frac{v\bar p_n + \bar p_{n-1}}{v \bar q_n + \bar q_{n-1}} - \frac{v \bar r_n + \bar r_{n-1}}{v \bar q_n + \bar q_{n-1}} \cdot \frac{vr_n + r_{n-1}}{vq_n + q_{n-1}} + \frac{vp_n + p_{n-1}}{vq_n + q_{n-1}}}^{1/2}.$$
    We can bring these fractions under the common denominator
    $$(v\bar q_n + \bar q_{n-1})(vq_n + q_{n-1}) = |q_n|^2\rbr{v + \frac{\bar q_{n-1}}{\bar q_n}}\rbr{v + \frac{q_{n-1}}{q_n}}.$$
    We also have 
    \begin{align*}
        (v \bar p_n + \bar p_{n-1})(vq_n + q_{n-1}) &= v^2\bar p_nq_n + v(\bar p_{n-1}q_n + q_{n-1}\bar p_n) + \bar p_{n-1}q_n \\
        (vp_n + p_{n-1})(v \bar q_n + \bar q_{n-1}) &= v^2p_n\bar q_n + v(p_{n-1} \bar q_n + \bar q_{n-1}p_n) + p_{n-1}\bar q_n \\
        (v \bar r_n + \bar r_{n-1})(v r_n + r_{n-1}) &= |r_n|^2v^2 + 2\Re(\bar r_nr_{n-1})v + |r_{n-1}|^2.
    \end{align*}
    Thus, simplifying the fractions gives 
    $$\abs{\frac{(2\Re(p_n \bar q_n) - |r_n|^2)v^2 + 2\Re(\bar p_{n-1}q_n + q_{n-1}p_n - \bar r_nr_{n-1})v + 2\Re(p_{n-1}q_{n-1}) - |r_{n-1}|^2}{|q_n|^2\rbr{v + \frac{\bar q_{n-1}}{\bar q_n}}\rbr{v + \frac{q_{n-1}}{q_n}}}}^{1/2}.$$
    However, note that $2\Re(p_n \bar q_n) - |r_n|^2 = 0$, since $(r_n/q_n, p_n/q_n)$ defines a number in Siegel coordinates. Thus, we have 
    \begin{align*}
        d(g, h) &= \abs{\frac{2\Re(\bar p_{n-1}q_n + q_{n-1}p_n - \bar r_nr_{n-1})v}{|q_n|^2\rbr{v + \frac{\bar q_{n-1}}{\bar q_n}}\rbr{v + \frac{q_{n-1}}{q_n}}}}^{1/2}
    \end{align*}
    Next, note that $d(g,h) \ne 0$, since continued fraction representations are unique when $\|\gamma_i\| \ge \theta$ by Proposition \ref{pringsheim}, hence
    $$\abs{\Re(\bar p_{n-1}q_n + q_{n-1}p_n - \bar r_nr_{n-1})}^{1/2} \ge 1,$$
    since the $p_n, q_n, r_n$ are all Gaussian integers. Next, the $q_n$ sequence is strictly increasing, since $\|\gamma_i\| \ge 2$, hence 
    \begin{align*}
        \rbr{\abs{v + \frac{\bar q_{n-1}}{\bar q_n}} \abs{v + \frac{q_{n-1}}{q_n}}}^{1/2} 
        \le \rbr{(|v| + 1)^2}^{1/2} 
        \le |v| + 1.
    \end{align*}
    Thus, 
    $$d(g,h) \ge \frac{|2v|^{1/2}}{|q_n|(|v| + 1)},$$
    which completes the proof. 
\end{proof}

To state our next result, we must define two maps. 

\begin{defn}\label{tau sigma defn}
For any $\Gamma \in \Omega^\HH$ and $n \in \NN$, define the maps $\tau_{\Gamma, n}$, $\sigma_{\Gamma, n}$ on $\mathcal{S}$ by 
\begin{align*}
    \sigma_{\Gamma, n}(u, v) &= \rbr{\frac{r_n+ u \tilde r_n - v r_{n-1}}{q_n + u\tilde q_n - v q_{n-1}}, \frac{p_n + u \tilde p_n - vp_{n-1}}{q_n + u\tilde q_n - v q_{n-1}}} \\
    \tau_{\Gamma,n}(u,v) &= \rbr{\frac{u\bar{\tilde r}_n - v \bar{\tilde q}_n - \bar{\tilde p}_n}{u \bar r_{n-1} - v \bar q_{n-1} - \bar p_{n-1}}, - \frac{u \bar r_n - v \bar q_n - \bar p_n}{u \bar r_{n-1} - v \bar q_{n-1} - \bar p_{n-1}}}.
\end{align*}
Note that if we identify $(u,v)$ with the vector $(1: u: v) \in \PP^2_\CC$, then we may may represent $\sigma_{\Gamma, n}$ and $\tau_{\Gamma, n}$ with the following matrices.
\begin{align*}
    \sigma_{\Gamma, n} \threevec{1}{u}{v} &= \begin{pmatrix}
        q_n & \tilde q_n & - q_{n-1} \\
        r_n & \tilde r_n & - r_{n-1} \\
        p_n & \tilde p_n & - p_{n-1}
    \end{pmatrix} \threevec{1}{u}{v} = Q_n \threevec{1}{u}{v}\\
    \tau_{\Gamma, n} \threevec{1}{u}{v} &= \bar{\begin{pmatrix}
        -p_{n-1} & r_{n-1} & -q_{n-1} \\
        -\tilde p_n & \tilde r_n & - \tilde q_n \\
        p_n & -r_n & q_n 
    \end{pmatrix}} \threevec{1}{u}{v} = \JJ Q_n^\dagger \JJ \threevec{1}{u}{v}.
\end{align*} 
\end{defn}
Note that $\sigma_{\Gamma, n}$ and $\tau_{\Gamma, n}$ are inverses in light of Lemma \ref{matrixrelations} (which says that $\inv Q_n = \JJ Q_n^\dagger \JJ$). 

The next lemma shows that these maps are bi-Lipschitz on cylinder sets and that $\tau_{\Gamma, n}$ coincides with $T^n$ on $\mathcal{C}_n(\Gamma)$. It is a key tool in our proof of Theorem \ref{goodsthmHeisenberg}.

\begin{lemma}
    \label{bilipschitz}
    For any $\Gamma = \{\gamma_i\}_{i=1}^{\infty} \in \Omega^\HH$ and any $n \in \NN$, the map $\tau_{\Gamma,n}$ acts on $\mathcal{C}_n(\Gamma)$  via 
    $$[0; \gamma_1, \dots, \gamma_n, h_1, \dots, h_n] \mapsto [0; h_1, h_2, \dots],$$
    i.e., $\tau_{\Gamma,n} = T^n$ on $\mathcal{C}_n(\Gamma)$. 
    Moreover, for all $g,h \in \mathcal{C}_n(\Gamma)$, 
    $$\frac{\abs{q_{n}}}{\calR^4}d(g,h) \le d(\tau_{\Gamma, n}(g), \tau_{\Gamma, n}(h)) \le \calR^4 \abs{q_n}d(g,h),$$
    so $\tau_{\Gamma, n}$ is bi-Lipschitz on $\mathcal{C}_n(\Gamma)$. Furthermore, if $\Delta = \cbr{\delta_i}_{i=1}^{\infty} \in \Omega^{\HH}$, $m \in\NN$, and $T^n[\mathcal C_n(\Gamma)]=  T^m[\mathcal C_m(\Delta)]$, then the map from $\mathcal C_n(\Gamma)$ to $\mathcal C_m(\Delta)$ given by 
    $$[0; \gamma_1, \dots, \gamma_n, h_1, h_2,\dots] \mapsto [0; \delta_1, \dots, \delta_m, h_1, h_2, \dots]$$
    is bi-Lipschitz.
\end{lemma}

\begin{proof}
    By Proposition \ref{linfracmap}, the restriction of $\sigma_{\Gamma,n}$ gives a map $T^n[\calC_n(\Gamma)] \to \calC_n(\Gamma)$, with inverse $\tau_{\Gamma, n}$. To establish the inequality, we use the formula \eqref{distance} for the distance between two points and the matrix representation of $\tau_{\Gamma,n}$. We find  
    \begin{align*}
        \JJ(\tau_{\Gamma, n}(g), \tau_{\Gamma, n}(h)) = \bar g \JJ Q_n \JJ \JJ \JJ Q_n^\dagger \JJ h = \bar g \JJ h = \JJ(g, h). 
    \end{align*}
    This means  
    $$d(\tau_{\Gamma, n}(g), \tau_{\Gamma, n}(h)) = \frac{d(g,h)}{\abs{\bar ur_{n-1} - \bar v q_{n-1} - p_{n-1}}^{1/2}\abs{\bar u' r_{n-1} - \bar v' q_{n-1} - p_{n-1}}^{1/2}},$$
    where $g = (u,v)$ and $h = (u',v')$. 
    By Lemma \ref{convergentdistance_v}, the first factor in the denominator is 
    $$
\abs{\bar ur_{n-1} - \bar v q_{n-1} - p_{n-1}}^{1/2}
=
|q_{n-1}|^{1/2} d\rbr{g, \rbr{\frac{r_{n-1}}{q_{n-1}}, \frac{p_{n-1}}{q_{n-1}}}}
\asymp \abs{\frac{v_{n-1}}{q_{n-1}}}^{1/2}
    $$
with implicit constant $\calR$. The analogous bound holds for the second factor in the denominator.    
So we obtain 
    $$d(\tau_{\Gamma, n}(g), \tau_{\Gamma, n}(h)) \asymp \frac{\abs{q_{n-1}}}{\abs{v_{n-1}v_{n-1}'}^{1/2}}d(g,h)$$
with implicit constant $\mathcal{R}^2$. 
Since $g,h \in \mathcal{C}_n(\Gamma)$, the first $n$ continued fraction digits of $g$ and $h$ are exactly $\gamma_1,\ldots,\gamma_n$. Moreover, since $q_{n-1}$, and $q_{n}$ are completely determined by those digits, 
Lemma \ref{denomgrowth} implies that $\abs{q_{n-1}/v_{n-1}}^{1/2} \asymp \abs{q_n}^{1/2}$ and $\abs{q_{n-1}/v'_{n-1}}^{1/2}  \asymp \abs{q_n}^{1/2}$ with implicit constant $\calR$. Applying these estimates above gives the desired inequality. 
\end{proof}

\section{Proof of Theorem \ref{goodsthmHeisenberg}}
\label{goodsthmprf}
In this section, we prove Theorem \ref{goodsthmHeisenberg}. We start by explaining the strategy at a high level. 
Define the following sets.
\begin{defn}
    \begin{align*}
        E &= \cbr{h \in K : CF(h) = \cbr{\gamma_i}, \lim_{i \to \infty}\norm{\gamma_i} = \infty} 
        \\ 
        E_L' &= \cbr{h \in K : CF(h) = \cbr{\gamma_i}, \liminf_{i \to \infty} \norm{\gamma_i} \ge L} \\
        E_L &= \cbr{h \in K : CF(h) = \cbr{\gamma_i}, \norm{\gamma_i} \ge L} 
        \\
        E_L^M &= \cbr{h \in K : CF(h) = \cbr{\gamma_i}, L \le \norm{\gamma_i} \le M} \\
        E_{f,g} &= \cbr{h \in K : CF(h) = \cbr{\gamma_i},  f(i) \le \norm{\gamma_i} \le g(i)}
    \end{align*}
 where $M \geq L > 0$ and  $f, g : \NN \to \RR^{\ge 0}$. 
\end{defn}

It is clear that $E_{f, g} \subset E$, provided that $f(i) \to \infty$ as $i \to \infty$. It is also clear that $E \subset E_L'$ for all $L>0$. We will use the Generalized Jarn\'ik Lemmas of Robert \cite{GonThesis}, \cite{Gon20} to prove $\lim_{L \to \infty} \dim_H(E_{L}') = 2$ and $\dim H(E_{f,g}) = 2$ (under suitable assumptions on $f$ and $g$.) These two results imply $\dim_H E = 2$, which is exactly Theorem \ref{goodsthmHeisenberg}.

The Generalized Jarn\'ik Lemmas are given in 
Section \ref{gen jarnik lemma section}. 
The desired statements about the Hausdorff dimension of $E_{f,g}$ and $E_L'$ are proved in Section \ref{hausdorff dimension section} (the sets $E_L$ and $E_L^M$ are used there).

\subsection{Generalized Jarn\'ik Lemmas}\label{gen jarnik lemma section}
The Generalized Jarn\'ik Lemmas are generalizations of the key lemmas in Jarn\'ik's work \cite{Jarnik-badly}, where it was first proved that the badly approximable real numbers have full Hausdorff dimension. They provide a convenient abstract framework for computing the Hausdorff dimensions of various sets defined via bounds on the coefficients of continued fraction expansions. The key idea is that all such sets have a recursive structure, which can be leveraged in Hausdorff dimension computations. We make these ideas precise in the following definition. 

\begin{defn}\label{DefDSTL}
Let $(X,d)$ be a complete metric space. A family of compact sets $\calA$ is \textbf{diametrically strongly tree-like} if $\calA=\bigcup_{n=0}^{\infty} \calA_n$ where each $\calA_k$ is finite, $\#\calA_0 = 1$, and
\begin{enumerate}[label=\roman*.]
\item $\forall A\in\calA \quad |A|>0$,
\item $\forall n\in\NN \quad \forall A,B\in\calA_n \quad (A=B)\lor (A\cap B=\emptyset)$,
\item $\forall n\in\NN \quad \forall B\in\calA_n \quad \exists A\in\calA_{n-1}\quad B\subseteq A$,
\item $\forall n\in\NN \quad \forall A\in\calA_{n-1} \quad \exists B\in\calA_{n}\quad B\subseteq A$,
\item $d_n(\calA):=\max\{|A|:A\in\calA_n\}\to 0$ as $n\to\infty$.
\end{enumerate}
For each $n\in\NN_0$ and each $A\in\calA_n$, the \textbf{descendants} of $A$ are the members of $D(A)=\{B\in\calA_{n+1}: B\subseteq A\}$. The quantity $d_n(\calA)$ is the $n$\textbf{-th stage diameter}. The \textbf{limit set} of $\calA$, $\mathbf{A}_{\infty}$, is 
\[
\mathbf{A}_{\infty}:= \bigcap_{n=0}^{\infty} \bigcup_{A\in\calA_n} A.
\]
\end{defn}

\begin{lemma}[First Generalized Jarn\'ik Lemma, \cite{Gon20}]\label{LeGJL01}
Let $\calA$ be a diametrically strongly tree-like family of compact sets with limit set $\bfA_{\infty}$. Suppose that
\begin{equation}\label{GJL01}
\liminf_{n\to\infty} \frac{\log\rbr{ d_n(\calA)^{-1}}}{n}>0,
\end{equation}
and that there exists a sequence in $(0,1)$, $(B_n)_{n\geq 1}$, such that
\begin{equation}\label{GJL02}
\limsup_{n\to\infty} \frac{\log\log\rbr{B_n^{-1}}}{\log n}<1,
\end{equation}
\begin{equation}\label{GJL03}
\forall n\in\NN \quad \forall A\in\calA_n \quad \forall\,Y,Z\in D(A) 
\quad 
\rbr{Y\neq Z \implies d(Y,Z)\geq B_n |A|}.
\end{equation}
If for $s>0$ there exists some $c>0$ satisfying
\begin{equation}\label{GJL04}
\forall \mfX\in 2^{\calA} \quad \rbr{ \#\mfX<+\infty  \quad\&\quad  \bfA_{\infty}\subseteq \bigcup_{A\in\mfX} A  
\quad\implies\quad
\Lambda_s\mfX>c},
\end{equation}
then $\dim_H \bfA_{\infty}\geq s$.
\end{lemma}

The condition (\ref{GJL04}) can be difficult to check in practice, but is implied by the following condition, which is easier to check. 
$$\forall n \in \NN \quad \forall A \in \calA_n \quad \sum_{B \in D(A)} \abs{B}^s \ge \abs{A}^s.$$
It can be shown (\cite{Gon20}) that the above condition implies (\ref{GJL04}), and this will be the condition that we use to prove Lemmas \ref{elmdimbounds} and \ref{efgdim}.

\begin{lemma}[Second Generalized Jarn\'ik Lemma, \cite{Gon20}]\label{LeGJL02}
Let $\calA$ be a  family of compact sets satisfying conditions i., iii., iv., v. of Definition \ref{DefDSTL} and such that for each $\calA_k$, $k\geq 1$, is at most countable.  

Let $s>0$. If 
\begin{equation}\label{GJL05}
\forall k\in\NN \quad \forall A\in\calA_k \quad
\sum_{B\in D(A)} |B|^s  \leq |A|^s,
\end{equation}
then $\dim_H \bfA_{\infty}\leq s$.
\end{lemma}

\subsection{Hausdorff Dimensions}\label{hausdorff dimension section}
In this section, we apply the Generalized Jarn\`ik Lemmas to compute the Hausdorff dimension of the sets $E_L'$, and $E_{f,g}$. 

\begin{lemma}\label{elmdimbounds} \hspace{1pt}
    \begin{enumerate}[(a)]
        \item $\lim_{M \to \infty} \dim_H E_L^M \geq 2$ for every $L \ge 3$. 
        \item $\lim_{L \to \infty}\dim_H E_L = 2$.
        \item $\lim_{L \to \infty}\dim_H E_{L}' = 2$.
    \end{enumerate}
\end{lemma}

Before getting into the details of the proof of Lemma \ref{elmdimbounds}, we make two observations which reduce what we need to prove.   
First, since $E_L^M \subseteq E_L$, part (a) implies $\lim_{L \to \infty} \dim_ H E_L \geq 2$. Thus the proof of part (b) is all about establishing $\lim_{L \to \infty} \dim_ H E_L \leq 2$. 
Second, part (c) follows from (b) and the following lemma. 

\begin{lemma} \label{dimeleqdimelprime}
    For any $L > 0$, we have $\dim_H E_L = \dim_H E'_L$.
\end{lemma}
\begin{proof}
    See Lemma 2.4 in \cite{Gon20}. The proof is the same, and depends only on the fact that the maps from Lemma \ref{bilipschitz} are bi-Lipschitz. 
\end{proof}

We now begin the proof of Lemma \ref{elmdimbounds}. 

\begin{proof}[Proof of Lemma \ref{elmdimbounds}(a)]
    We apply the First Generalized Jarn\'ik Lemma to the family of sets
    $$\calA_j \coloneq \cbr{\Cl(\calC_n(\Gamma) \cap E_3) \mid \Gamma \in \Omega_0, \forall j \in \cbr{1, \dots, n}, L \le \norm{\gamma_i} \le M},$$
    for $L \ge 3$ and some $M$ large enough so that the $\calA_j$ have more than one element. To check condition (\ref{GJL01}), note that 
    $$d_n(\calA) \le \frac{c}{\abs{q_n}},$$
    for a constant $c$, by Lemma \ref{cylinderbounds}. 
    Then 
$$ \log(d_n(\calA)^{-1}) \ge \log(\abs{q_n}/c),$$
    and $\abs{q_n} \ge 2^{n/2}$, by Proposition \ref{denomincreasing}. This satisfies \eqref{GJL01}.
    For the condition \eqref{GJL02}, let $k$ be the constant of Lemma \ref{lincombsbndedbelow} and define $B_n = k/(2\sqrt[4]2\calR^5(2M^2 + 1))$, for all $n$. This trivially satisfies the second condition on the growth of the $B_n$. To satisfy condition (\ref{GJL03}), let $A \in \calA_j$. We must show that any two descendants of $A$, $Y$ and $Z$, satisfy
    $$d(Y, Z) \ge B_n|A|.$$
    Write
    $$A = \Cl(\calC_n(\Gamma) \cap E_3), \quad \Gamma \in \HH^n, \forall j \in \{1, \dots, n\}, L \le \norm{\gamma_i} \le M.$$
    Then our descendants $Y$ and $Z$ are obtained from $\Gamma$ by appending Heisenberg integers to the (finite) sequence $\Gamma$, so write
    $$Y = \Cl(\calC_n(\Gamma b) \cap E_3), \quad L \le \norm{b} \le M,$$
    $$Z = \Cl(\calC_n(\Gamma c) \cap E_3), \quad L \le \norm{c} \le M.$$
    Let $g \in Y$ and $g' \in Z$. By Lemma \ref{bilipschitz}, we see that 
    $$d(g, g') \ge \frac{d(\tau_{\Gamma, n}(g), \tau_{\Gamma, n}(g'))}{\calR^4 \abs{q_n}}.$$
    Write $h$ and $h'$ for the images of $g$ and $g'$ under $\tau_{\Gamma, n}$, respectively. Note that 
    \begin{align*}
        h = [0; b, \delta_2, \delta_3, \dots] \\
        h' = [0; c, \delta_2', \delta_3', \dots],
    \end{align*}
    where, in particular, $\norm{\delta_2}, \norm{\delta_2'} \ge 3$. Using properties of the Kor\'anyi inversion \eqref{korinv}, we have 
    $$d(h, h') = \norm{h} \cdot \norm{h'} d(\iota h, \iota h').$$
    The hypotheses of Lemma \ref{lincombsbndedbelow} apply to $d(\iota h, \iota h')$, so we have $d(\iota h, \iota h') > k$. Next, write $b = (u_b, v_b)$ and $Th = (u, v)$, and note that $\abs{u_b}, \abs{v_b} \le M^2$ by hypothesis, and $\abs{u}, \abs{v} < 1$, since $(u,v) \in K$. Then we have 
    \begin{align*}
        \norm{h} &= \norm{\rbr{-\frac{u_b + u}{v_b + \bar u_b u + v}, \frac{1}{v_b + \bar u_b u + v}}} \\
        &= \abs{\frac{1}{v_b + \bar u_b u + v}}^{1/2} \\
        &> \abs{\frac{1}{2M^2 + 1}}^{1/2}.
    \end{align*}
    Thus, we have 
    $$d(\tau_{\Gamma, n}(g), \tau_{\Gamma, n}(g')) > \frac{k}{2M^2+1}.$$
    Applying this lower bound as well as the bounds from Lemma \ref{cylinderbounds}, we obtain
    $$d(g, g') \ge \frac{k}{\calR^4(2M^2 + 1)} \cdot \frac{1}{\abs{q_n}} \ge B_n\abs{A}.$$
    Since this holds for any arbitrary elements $g \in Y$ and $g' \in Z$, we conclude that 
    $$d(Y, Z) \ge B_n|A|,$$
    satisfying \eqref{GJL03}. 

    To check the final condition, \eqref{GJL04}, first note that we can choose an $M$ large enough so that the set $\cbr{\delta \in \HH(\ZZ) \mid L \le \|\delta\| \le M}$ has size at least $M^4$. Using Lemma \ref{cylinderbounds}, we see
    $$\sum_{L \le \norm{\delta} \le M} \abs{\calC_{n+1}(\Delta \delta) \cap E_3}^s \ge \sum_{L \le \norm{\delta} \le M} \frac{\omega^s}{\abs{q_{n+1}(\Delta \delta)}^s}.$$
    By Corollary \ref{denombounds}, $\abs{q_{n+1}} \le 16 \calR^2 M^2\abs{q_n}$
    Thus, we obtain 
    \begin{align*}
        \sum_{L \le \norm{\delta} \le M} \abs{\calC_{n+1}(\Delta \delta) \cap E_3}^s &\ge \frac{\omega^s}{16^s M^{2s}\calR^{2s}} \sum_{L \le \norm{\delta} \le M} \frac{1}{\abs{q_n}^s} \\
        &\ge \frac{M^4 \omega^s}{16^s M^{2s}\calR^{2s}\abs{q_n}^s} \\
        &\ge \frac{M^{4 - 2s}\omega^s}{2^{21s/4}\calR^{3s}} \abs{\calC_n(\Delta) \cap E_3}^s.
    \end{align*}
    The last inequality is obtained by another application of Lemma \ref{cylinderbounds}. Now, in order for the coefficient of $\abs{\calC_n(\Delta) \cap E_3}^s$ to be at least one, we must have 
    \begin{align*}
        \frac{M^{4 - 2s}\omega^s}{2^{21s/4}\calR^{3s}} 
        \ge 
        1 
        \end{align*}
    or equivalently 
    \begin{align*}
        s 
        \le \frac{4\log M}{2\log M + \frac{21}{4}\log 2 + 3\log \calR - \log \omega}.
    \end{align*}
    
    As $M \to \infty$, the fraction above goes to $2$, so we conclude that $0 \le s \le 2$. For such $s$, we have $s \le \dim_H E_L^M$, by the First Generalized Jarn\'ik Lemma. 
    \end{proof}
\begin{proof}[Proof of Lemma \ref{elmdimbounds}(b)]
    We apply the First Generalized Jarn\'ik Lemma to the natural family of sets
    $$\calA^L_n = \cbr{\Cl(\calC_n(\Gamma) \cap E_3) : \Gamma = (\gamma_1, \dots, \gamma_n), L \le \min_{i}\norm{\gamma_i}}.$$
    All the conditions in this part are checked similarly except for (\ref{GJL05}), which we will prove more carefully. Using Lemma \ref{cylinderbounds} and Corollary \ref{denombounds}, we have
    \begin{align*}
        \sum_{\norm{\delta} \ge L} \abs{\calC_{n+1}(\Delta\delta) \cap E_3}^{2 + \epsilon} &\le \sum_{\norm{\delta} \ge L} \frac{2^{5/4(2 + \epsilon)} \calR^{2 + \epsilon}}{\abs{q_{n+1}(\Delta \delta)}^{2+\epsilon}} \\
        &\le \frac{2^{21/4(2 + \epsilon)}\calR^{3 + \epsilon}}{\abs{q_n}^{2 + \epsilon}} \sum_{\norm{\delta} \ge L} \frac{1}{\abs{\beta_{\delta}}^{2 + \epsilon}} \\
        &\le c(\epsilon)\abs{\calC_n(\Delta) \cap E_3}^{2 + \epsilon}\sum_{|z|^4 + t^2 \ge L^4} \frac{1}{\rbr{|z|^4 + t^2}^{1/2(2 + \epsilon)}}.
    \end{align*}
    It suffices now to get an upper bound (in terms of $L$ and $\epsilon$) on the above sum. Note that 
    \begin{align*}
        \sum_{|z|^4 + t^2 \ge L^4} \frac{1}{\rbr{|z|^4 + t^2}^{1/2(2 + \epsilon)}} &\le \iint_{r^4 + t^2 \ge L^4} \frac{r\,dr\,dt}{\rbr{r^4 + t^2}^{1/2(2 + \epsilon)}}\\
        &= \iint_{s^2 + t^2 \ge L^4} \frac{ds\,dt}{2(s^2 + t^2)^{1/2(2 + \epsilon)}} \\
        &= \int_0^{2\pi} \int_{L^2}^\infty \frac{d\rho\, d\theta}{2\rho^{1 + \epsilon}} \\
        &= \frac{\pi}{2\epsilon L^{2\epsilon}}.
    \end{align*}
    Note that we have used the substitution $r^2 = s$, followed by $\rho^2 = s^2 + t^2$. The integral above can be made arbitrarily small for any $\epsilon$ by choosing a large enough value of $L$. By the Second Generalized Jarn\'ik Lemma, we can conclude that 
    $$\dim_H E_L \le 2 + \epsilon.$$
\end{proof}

Finally, we compute the Hausdorff dimension of $E_{f,g}$ under some hypotheses on $f$ and $g$. 

\begin{lemma}\label{efgdim}
    Suppose $f, g : \NN \to \RR^{> 0}$ are functions such that for some fixed $c'$, with $0 < c' < 1$, we have $3 \le f(n) < c'g(n)$ for all $n \in \NN$. Suppose $f(n) \to \infty$ as $n \to \infty$ and 
    $$\limsup_{n \to \infty} \frac{\log \log g(n)}{\log n} < 1.$$
    Then $\dim_H E_{f, g} = 2$.
\end{lemma}

\begin{proof}
    First, since $E_{f, g} \subset E$, then $\dim_H E_{f,g} \le 2$ by Lemma \ref{elmdimbounds}. 
    To establish the reverse inequality, we apply the First Generalized Jarn\'ik Lemma to the family of sets 
    $$\{\Cl(\calC_n(\Gamma) \cap E_3 \mid n \in \NN, \Gamma = (\gamma_1, \dots, \gamma_n) \in \HH(\ZZ)^n, \forall j \in \{1, \dots, n\}, f(j) \le \norm{\gamma_j} \le g(j)\}$$
    The condition \eqref{GJL01} is checked identically as in Lemma \ref{elmdimbounds}. For \eqref{GJL02} and \eqref{GJL03}, define $B_n  = k/(2\sqrt[4]2\calR^5(2g(n+1)^2 + 1)).$ These $B_n$ satisfy \eqref{GJL02} by the growth condition on $g(n)$, and the same argument as in the proof of Lemma \ref{elmdimbounds} shows \eqref{GJL03} as well. 
    
    It only remains to check \eqref{GJL04}. Take $\omega$ as in Lemma \ref{cylinderbounds}. Applying this lemma along with Corollary \ref{denombounds} repeatedly, we find an absolute constant $c$ such that 
    \begin{align*}
        \sum_{f(n+1) \le \norm{\delta} \le g(n+1)} \abs{\calC_{n+1}(\Gamma\delta) \cap E^3}^s &\ge \omega^s \sum_{f(n+1) \le \norm{\delta} \le g(n+1)} \frac{1}{\abs{q_{n+1}(\Gamma\delta)}^s} \\
        &\ge \frac{\omega^s}{16^s\calR^{2s}} \sum_{f(n+1) \le \norm{\delta} \le g(n+1)} \frac{1}{g(n+1)^{2s}\abs{q_n}^s} \\
        &\ge \frac{c\omega^s}{16^s\calR^{2s}} \cdot \frac{g(n+1)^4 - f(n+1)^4}{g(n+1)^{2s}} \cdot \frac{1}{\abs{q_n}^s} \\
        &\ge \frac{c\omega^s(g(n+1)^4 - f(n+1)^4)}{2^{21s/4}\calR^{3s}g(n+1)^{2s}} \abs{\calC_n(\Gamma) \cap E_3}^s.
    \end{align*}
    Note that the constant $c$ comes from estimating the number of lattice points contained in the solid defined by
    $$f(n+1) \le \norm{g} \le g(n+1),$$
    see \cite{Dav51}. We want the coefficient of $\abs{\calC_n(\Gamma) \cap E_3}^s$ to be at least $1$, which means     
\begin{align*}
\frac{c\omega^s(g(n+1)^4 - f(n+1)^4)}{2^{21s/4}\calR^{3s}g(n+1)^{2s}} \ge 1
\end{align*}
or equivalently
\begin{align*}
s &\le \frac{4\log g(n+1) + \log\rbr{1 + \frac{f(n+1)^4}{g(n+1)^4}} + \log c}{2\log g(n+1) + 3 \log \calR + \frac{21}{4}\log 2 - \log \omega}.
\end{align*}

    Now, by hypothesis, $f(n) \to \infty$ as $n \to \infty$ and  there is some $0 < c' < 1$ such that $f(n) \le c'g(n)$ for all $n$, so the right hand side tends to 2 as $n \to \infty$. 
    Then the inequality holds for any $0 < s < 2$, and for all $n$ larger than than some $N$ depending on $s$. Then by Lemma \ref{LeGJL01}, $\dim_H E_{f,g} \ge 2$, which completes the proof. 
\end{proof}

As explained at the start of this section, Lemma \ref{elmdimbounds}(3) and Lemma \ref{efgdim} together imply Theorem \ref{goodsthmHeisenberg}. 

\bibliographystyle{myplain}
\bibliography{bibfile}    

\begin{thebibliography}{1}

\bibitem{Bal03}
Z.~M. Balogh, M.~Rickly, and F.~Serra~Cassano.
\newblock Comparison of hausdorff measures with respect to the euclidean and the heisenberg metric.
\newblock {\em Publicacions Matem{\`a}tiques}, 47(1):237--259, 2003.

\bibitem{Dav51}
H.~Davenport.
\newblock On a principle of lipschitz.
\newblock {\em Journal of the London Mathematical Society}, 26:179--183, 1951.

\bibitem{Goo41}
I.~Good.
\newblock The fractional dimensional theory of continued fractions.
\newblock {\em Proc. Cambridge Philos. Soc.}, 1941.

\bibitem{Jarnik-badly}
A.~Khintchine.
\newblock Zur metrischen {T}heorie der diophantischen {A}pproximationen.
\newblock {\em Math. Z.}, 24(1):706--714, 1926.

\bibitem{LukVan}
A.~Lukyanenko and J.~Vandehey.
\newblock Continued fractions on the heisenberg group.
\newblock {\em Acta Arithmetica}, 167:19--42, 2015.

\bibitem{LV20}
A.~Lukyanenko and J.~Vandehey.
\newblock Intrinsic diophantine approximation in carnot groups and in the siegel model of the heisenberg group.
\newblock {\em Monatsh Math}, 2020.

\bibitem{GonThesis}
G.~G. Robert.
\newblock {\em Complex Contiued Fractions}.
\newblock PhD thesis, Aarhus University, 2018.

\bibitem{Gon20}
G.~G. Robert.
\newblock Good’s theorem for hurwitz continued fractions.
\newblock {\em International Journal of Number Theory}, 16(07):1433--1447, 2020.

\bibitem{Vandehey_2016}
J.~Vandehey.
\newblock Diophantine properties of continued fractions on the heisenberg group.
\newblock {\em International Journal of Number Theory}, 12(02):541–560, February 2016.

\end{thebibliography}

\end{document}